\documentclass[12pt]{amsart}
\usepackage{multicol}
\usepackage{amssymb}
\usepackage{mathtools}
\usepackage{amsmath}
\usepackage{amsthm}
\usepackage{thmtools}
\usepackage{mathrsfs}
\usepackage[inline]{enumitem}
\usepackage[dvipdfmx]{graphicx}

\makeatletter
\def\@seccntformat#1{%
  \protect\textup{%
    \protect\@secnumfont
    \expandafter\protect\csname format#1\endcsname 
    \csname the#1\endcsname
    \protect\@secnumpunct
  }%
}

\theoremstyle{plain}
\declaretheorem[name=Theorem, numberwithin=section]{thm}
\newtheorem{lem}[thm]{Lemma}
\newtheorem{cor}[thm]{Corollary}
\newtheorem{conj}[thm]{Conjecture}

\theoremstyle{definition}

\newtheorem*{exa}{Example}
\newtheorem*{rem}{Remark}

\newcommand{\righta}{($\Rightarrow$)}

\newcommand{\thmmaximum}{
	If $\mathscr{S}(W)\neq\emptyset$, 
	$M=(W-W)^c$ is the maximum set in $\mathscr{S}(W)$. 
}

\newcommand{\corexistssubtractionset}{
	We put $M=(W-W)^c$. 
	Then, we have
	\begin{align*}
		\mathscr{S}(W)\neq\emptyset&\Longleftrightarrow\mathcal{P}(M)=W \\
		&\Longleftrightarrow W^c\subset W+M \\
		&\Longleftrightarrow \mathcal{X}=W\cup (W+M). 
	\end{align*}

}

\newcommand{\thmminimum}{
	Let $S$ be a subset of $\mathcal{X}\smallsetminus\{\vec{0}\}$ and let $W=\mathcal{P}(S)$ and $M=(W-W)^c$. 
	Then $S$ is minimum in $\mathscr{S}(W)$, 
	when 
	\[
		(S-M)\cap W=\{\vec{0}\}. 
	\]
}

\newcommand{\thmconvexity}{
	Let $S_1, S_2, S$ be subsets of $\mathcal{X}\smallsetminus\{\vec{0}\}$. 
		If $S_1, S_2\in\mathscr{S}(W)$ and $S_1\subset S\subset S_2$, 
		then we have $S\in\mathscr{S}(W)$. 
}

\newcommand{\cordescribe}{
	If $\mathscr{S}(W)$ has the minimum element, we have
	\[
		\mathscr{S}(W)=\{S\subset\mathcal{X}\smallsetminus\{\vec{0}\}\mid \mathrm{Min}(\mathscr{S}(W))\subset S\subset \mathrm{Max}(\mathscr{S}(W))\}. 
	\]
	Here, $\mathrm{Max}(\mathscr{S}(W))$ and $\mathrm{Min}(\mathscr{S}(W))$ are the maximum element and the minimum element of $\mathscr{S}(W)$, respectively. 
}

\title[subtraction sets with common $\mathcal{P}$-positions in subtraction games]
{Extremal elements of the family of subtraction sets\\ with common $\mathcal{P}$-positions in subtraction games}
\author[T. Maki]{Takuto Maki}
\date{}

\address{
	Graduate School of Science and Engineering,
	Kagoshima University,
	Kagoshima 890-0065, Japan
}
\email{takupi0311@gmail.com}
\subjclass[2020]{
	91A46. 
}
\keywords{
	subtraction game, 
	reflexive game, 
	$\mathcal{P}$-position, 
	maximum subtraction set, 
	minimum subtraction set, 
	convexity. 
}

\begin{document}
\maketitle

\begin{abstract}
	We consider the family of subtraction sets sharing $\mathcal{P}$-positions in subtraction games, and discuss its extremal elements. 
	For a set of positions $W$, we denote by $\mathscr{S}(W)$ the family 
	of subtraction sets whose $\mathcal{P}$-position set coincides with $W$. 
	We give the following results on $\mathscr{S}(W)$: 
	(1) the existence of the maximum element and its description; 
	(2) a criterion for $\mathscr{S}(W)$ to be non-empty; 
	(3) a sufficient condition for a set to be minimum in $\mathscr{S}(W)$; 
	(4) the convexity of $\mathscr{S}(W)$. 
	Using these results, we can also describe $\mathscr{S}(W)$, whenever it has a minimum element. 
\end{abstract}
\maketitle


\section{Introduction}

	In this paper, we consider $n$-pile subtraction games 
	and look at the family $\mathscr{S}(W)$ of subtraction sets whose $\mathcal{P}$-position set is $W$, focusing on its extremal elements. 
	Different subtraction sets may share the same set of $\mathcal{P}$-positions. 
	This naturally leads to the problem of understanding the structure of the family $\mathscr{S}(W)$. 
	Our main results are as follows
	(notation will be defined a bit later): 
	\begin{enumerate}
		\item[(1)] $M=(W-W)^c$ is maximum in $\mathscr{S}(W)$, if $\mathscr{S}(W)\neq\emptyset$. 
		\item[(2)] $\mathscr{S}(W)$ is non-empty, if and only if $\mathcal{P}(M)= W$. 
		\item[(3)] For $S\in\mathscr{S}(W)$, $S$ is minimum in $\mathscr{S}(W)$ if $(S-M)\cap W=\{\vec{0}\}$
		\item[(4)] $\mathscr{S}(W)$ is convex. 
	\end{enumerate}
	We fix $n \in \mathbb{N} = \{1, 2, \ldots\}$ and let $\mathcal{X}=(\mathbb{N}_0)^n$ be the set of all positions, where $\mathbb{N}_{0}=\mathbb{N}\cup\{0\}$. 
	For $S \subset \mathcal{X} \smallsetminus \{\vec{0}\}$, 
	we denote by $G(S)$ the normal-play subtraction game determined by $S$. 
	Namely, $G(S)$ is the game where the set of successor positions of $x\in\mathcal{X}$ is given by $x-S$, and the last player to move wins. 
	Here, we put 
	\begin{align*}
		&U+V\coloneqq \{x\in\mathcal{X}\mid \exists u\in U, \exists v\in V, x=u+v\}, \\
		&u+V\coloneqq \{x\in\mathcal{X}\mid \exists v\in V, x=u+v\}, \\
		&U-V\coloneqq \{x\in\mathcal{X}\mid \exists u\in U, \exists v\in V, x=u-v\}, \\
		&u-V\coloneqq \{x\in\mathcal{X}\mid \exists v\in V, x=u-v\}
	\end{align*}
	for $u\in\mathcal{X}$ and $U, V\subset \mathcal{X}$. 

	For $S\subset\mathcal{X}\smallsetminus\{\vec{0}\}$, let $\mathcal{P}(S)$ and $\mathcal{N}(S)$ denote the $\mathcal{P}$-position set and $\mathcal{N}$-position set in $G(S)$. 
	In this paper, we consider the family of subtraction sets that share the same $\mathcal{P}$-positions. 
	Namely, let $W$ be a subset of $\mathcal{X}$, and we put 
	\[
		\mathscr{S}(W)\coloneqq\{S\subset\mathcal{X}\smallsetminus\{\vec{0}\}\mid\mathcal{P}(S)=W\}. 
	\]
	For the maximum element of $\mathscr{S}(W)$, the following theorem holds: 
	\begin{thm}\label{thm: maximum-element-ab}
		\thmmaximum
	\end{thm}

	Duch\^{e}ne et al. \cite{Invariant-games} pointed out that for a given set $W$, the family $\mathscr{S}(W)$ is not necessarily non-empty. 
	In addition, in \cite{Converge-of-dual}, Larsson asked whether there exists a method to determine the non-emptiness of $\mathscr{S}(W)$ (Larsson's Question~1). 
	By using Theorem~\ref{thm: maximum-element-ab}, we can answer this question as follows: 
	
	\begin{thm}\label{thm: criterion-for-existence-ab}
		\corexistssubtractionset
	\end{thm}
	
	The minimum element of $\mathscr{S}(W)$ does not always exist even if $\mathscr{S}(W)$ is non-empty. 
	We provide a sufficient condition for the existence of the minimum element in $\mathscr{S}(W)$. 
	
	\begin{thm}\label{thm: sufficient-of-minimum-ab}
		\thmminimum
	\end{thm}
	
	In addition, $\mathscr{S}(W)$ is convex: 
	
	\begin{thm}\label{thm: convexity-of-S(W)-ab}
		\thmconvexity
	\end{thm}
	
	By this convexity and Theorem~\ref{thm: maximum-element-ab}, 
	we can describe $\mathscr{S}(W)$ when there exists the minimum element in $\mathscr{S}(W)$ as follows: 

	\begin{cor}\label{cor: describe-S(W)-ab}
		\cordescribe
	\end{cor}
	
	In these results, we focused on the maximum and the minimum element of $\mathscr{S}(W)$. 
	The author also gave related results on minimal elements of $\mathscr{S}(W)$ in \cite{Reflexive-and-minimal}. 
	Namely, when $S$ is reflexive, $S$ is minimal in $\mathscr{S}(\mathcal{P}(S))$. 
	Here, we say that $S$ is reflexive when $(S^*)^*=S$, where $S^*=\mathcal{P}(S)\smallsetminus\{\vec{0}\}$. 
	This reflexivity is frequently observed in well-known games, and many of the minimal elements derived from reflexivity are, in fact, minimum. 
	Elementary School Nim is a typical example of this phenomenon: 
	
	\begin{exa}
		We consider the case of $\mathcal{X}=\mathbb{N}_0$ and $S=\{1, 2, 3\}$. 
		Let us refer to the game $G(S)$ as ``Elementary school Nim,'' 
		because this game is frequently played by elementary school students. 
		In this game, we have $\mathcal{P}(S)=4\mathbb{N}_0$. 
		Namely, we have $S\in\mathscr{S}(4\mathbb{N}_0)$. 
		Let us discuss extremal elements in $\mathscr{S}(4\mathbb{N}_0)$. 
		
		First, the maximum element in $\mathscr{S}(4\mathbb{N}_0)$ is calculated by using Theorem~\ref{thm: maximum-element-ab} as follows: 
		\begin{align*}
			M=(W-W)^c=(4\mathbb{N}_0-4\mathbb{N}_0)^c
			=(4\mathbb{N}_0)^c
			=\{1, 2, 3, 5, 6, 7, 9, \ldots\}
			=4\mathbb{N}_0+\{1, 2, 3\}. 
		\end{align*}
		
		Next, since Elementary School Nim is a reflexive subtraction game, 
		we see that $S$ is minimal in $\mathscr{S}(4\mathbb{N}_0)$ from this reflexivity (see \cite{Reflexive-and-minimal} for the details). 
		In fact, $S$ is minimum in $\mathscr{S}(4\mathbb{N}_0)$, as can be easily and directly verified. 
		We can also check this fact by using Theorem~\ref{thm: sufficient-of-minimum-ab}. 
		Indeed, using the calculation of $M=(W-W)^c=4\mathbb{N}_0+\{1, 2, 3\}$, we have 
		\[
			S-M=\{0, 1, 2, 3\}
		\]
		and we see that $(S-M)\cap W=\{\vec{0}\}$. 
	\end{exa}
	
	Classical Nim is also a typical example of this phenomenon. 
	We can use Theorem~\ref{thm: sufficient-of-minimum-ab} to show that the minimal element derived from reflexivity is actually minimum under a certain condition. 
	See Section 3 for the details. 

	\begin{rem}
		It should be noted that what is referred to as a ``subtraction game" in this paper is called an ``invariant game" in the previous studies \cite{Invariant-games}, \cite{Converge-of-dual}, \cite{Reflexivity}. 
		The invariance means that each available move in a game can be played anywhere inside the game-board. 
	\end{rem}

	
\section{The maximum element of $\mathscr{S}(W)$}
	In this section, we discuss the maximum element of $\mathscr{S}(W)$ and prove Theorem~\ref{thm: maximum-element-ab} and Theorem~\ref{thm: criterion-for-existence-ab}. 
	
	In an impartial game, positions are referred to as $\mathcal{P}$-positions if they are winning for the previous player, and $\mathcal{N}$-positions if they are winning for the next player. 
	It is well known that every position is either a 
	$\mathcal{P}$-position or an $\mathcal{N}$-position. 
	Namely, we have $\mathcal{X} = \mathcal{P}\sqcup\mathcal{N}$, 
	where $\mathcal{X}$ is the set of all positions, 
	and $\mathcal{P}$ and $\mathcal{N}$ denote the sets of all $\mathcal{P}$-positions and $\mathcal{N}$-positions, respectively. 
	
	Let us consider subtraction games. 
	We fix $n \in \mathbb{N} = \{1, 2, \ldots\}$ and put $\mathcal{X}=(\mathbb{N}_0)^n$, where $\mathbb{N}_{0}=\mathbb{N}\cup\{0\}$. 
	We take $S\subset\mathcal{X}\smallsetminus\{\vec{0}\}$, and consider the subtraction game $G(S)$, namely the game where the set of successors of $x\in\mathcal{X}$ is given by $x-S$. 
	
	Let us denote by $\mathcal{P}(S)$ and $\mathcal{N}(S)$ the sets of $\mathcal{P}$-positions and $\mathcal{N}$-positions in $G(S)$, respectively. 
	Then $\mathcal{P}(S)$ is characterized as follows: 

	\begin{thm}\label{thm: criterion-for-P-position}
		For $A\subset\mathcal{X}$, we have
		\[
			A=\mathcal{P}(S)\Longleftrightarrow A^c=A+S
			\Longleftrightarrow\mathcal{X}=A\sqcup(A+S). 
		\]
	\end{thm}
	
	This theorem is essentially equivalent to Theorem 2.2 of \cite{Reflexive-and-minimal} 
	and its proof can be found there. 
	We also note the following lemma: 

	\begin{lem}\label{lem: rewrite-sum-of-set}
		For $T, U, V\subset \mathcal{X}$, we have
		\[
			(T+V)\cap U=\emptyset\Longleftrightarrow T\cap (U-V)=\emptyset. 
		\]
	\end{lem}
	
	\begin{proof}
		We prove \righta. 
		Assume that $(T+V)\cap U=\emptyset$. 
		Then, for any $t\in T, u\in U, v\in V$, we have $t+v\neq u$, namely $t\neq u-v$. 
		Therefore, we have the relation $T\cap (U-V)=\emptyset$. 
		The converse can be shown similarly. 
	\end{proof}

	\begin{rem}
		It is well known that $\mathcal{P}(S)$ is characterized as $A$ satisfing the following two conditions \cite{Winning-Ways}: 
		\begin{enumerate}
			\item[(i)] $\forall a\in A, \forall s\in S, a-s\notin A. $
			\item[(ii)] $\forall x\in A^c, \exists s \in S, x-s\in A. $
		\end{enumerate}
		Then, the following equivalences hold: 
		\begin{align*}
			(i)&\Longleftrightarrow A^c\supset A+S\Longleftrightarrow A\cap (A+S)=\emptyset
			\Longleftrightarrow (A-A)\cap S=\emptyset. \\
			(ii)&\Longleftrightarrow A^c\subset A+S\Longleftrightarrow \mathcal{X}=A\cup (A+S). 
		\end{align*}
		We note that condition (i) is easier to satisfy when $S$ is smaller. 
		More precisely, if (i) holds for $S=S_2$ and $S_1\subset S_2$, then (i) also holds for $S=S_1$. 
		On the other hand, condition (ii) is easier to satisfy when $S$ is larger. 
		More precisely, if (ii) holds for $S=S_1$ and $S_1\subset S_2$, then (ii) also holds for $S=S_2$. 
	\end{rem}

	 Let $W$ be a subset of $\mathcal{X}$, and put
	\[
		\mathscr{S}(W)\coloneqq\{S\subset\mathcal{X}\smallsetminus\{\vec{0}\}\mid\mathcal{P}(S)=W\}. 
	\]
	This is the main object of this paper. 
	It is trivial that $\mathscr{S}(W) = \emptyset$ if $\vec{0} \notin W$. 
	However, the criterion for $\mathscr{S}(W) = \emptyset$ is non-trivial. 
	In this section, we also consider this problem. 

	In the remainder of this section, we discuss the maximum element of $\mathscr{S}(W)$. 
	First, this family has the maximum element if it is non-empty: 

	\begin{thm}[Restatement of Theorem \ref{thm: maximum-element-ab}]\label{thm: maximum-element}
		\thmmaximum
	\end{thm}
	
	In addition, theorem~\ref{thm: maximum-element} gives us an answer to Larsson's Question 1 (the problem of determining the non-emptiness of $\mathscr{S}(W)$) posed in \cite{Converge-of-dual}. 

	\begin{thm}[Restatement of Theorem~\ref{thm: criterion-for-existence-ab}]\label{thm: criterion-for-existence-subtraction-set}
		\corexistssubtractionset
	\end{thm}

	\begin{proof}[Proof of Theorems~\ref{thm: maximum-element} and \ref{thm: criterion-for-existence-subtraction-set}]
		The set $M=(W-W)^c$ is the maximum among all sets $S$ satisfying the following equivalent conditions (i): 
		\[
			\forall a\in W, \forall s\in S, a-s\in W
			\Longleftrightarrow W\cap (W+S)=\emptyset
			\Longleftrightarrow (W-W)\cap S=\emptyset. 
		\]
		Thus, $M$ is the maximum element of $\mathscr{S}(W)$, 
		if the following equivalent conditions (ii) hold for $S=M$: 
		\[
			\forall b\in W^c, \exists s\in S, b-s\in W
			\Longleftrightarrow W^c\subset W+S
			\Longleftrightarrow \mathcal{X}=W\cup (W+S). 
		\]
		Conversely, if (ii) fails for $S=M$, no $S$ satisfying (i) can satisfy (ii), 
		because (ii) is easier to satisfy when $S$ is larger. 
		Thus, $\mathscr{S}(W)$ is empty in this case. 
		Therefore, if $\mathscr{S}(W)\neq\emptyset$, we have $\mathcal{P}(M)=W$ and $M$ is maximum in $\mathscr{S}(W)$. 
		Moreover, if $\mathscr{S}(W)=\emptyset$, it is immediate that $M\notin\mathscr{S}(W)$, that is $\mathcal{P}(M)\neq W$. 
		
		This argument shows Theorem~\ref{thm: maximum-element} and the equivalence of $\mathcal{P}(M)=W$ and $\mathscr{S}(W)\neq\emptyset$. 
		Moreover, since $S=M$ already satisfies (i), 
		whether $\mathcal{P}(M)=W$ holds depends on whether $S=M$ satisfies (ii). 
		This implies equivalence with the remaining two conditions of Theorem~\ref{thm: criterion-for-existence-subtraction-set}. 
	\end{proof}
	
	First, let us see a example of Theorem~\ref{thm: maximum-element}. 
	\begin{exa}
		We consider Standard Two-pile Nim. 
		This game is determined by $\mathcal{X}=(\mathbb{N}_0)^2$ and the subtraction set 
		\[
			S=\{(i, 0)\mid i>0\}\cup\{(0, j)\mid j>0\}. 
		\]
		Then, $\mathcal{P}(S)$ is equal to the diagonal set
		\[
			\Delta=\{(0, 0), (1, 1), (2, 2), \ldots\}. 
		\]
		The maximum element in $\mathscr{S}(W)$ is calculated as follows: 
		\[
			M=(W-W)^c=(\Delta-\Delta)^c=\Delta^c=\{(i, j)\mid i\neq j\}. 
		\]
	\end{exa}
	
	Regarding Theorem~\ref{thm: criterion-for-existence-subtraction-set}, we examine a simple case such that $\mathscr{S}(W) = \emptyset$. 
	
	\begin{exa}
		When $\mathcal{X}=\mathbb{N}_0$ and $W=\{0, 2, 3\}$, 
		$\mathscr{S}(W)$ is empty. 
		Indeed, we have
		\[
				\mathcal{P}(M)=\mathcal{P}((W-W)^c)=\{0, 1, 2, 3\}\neq W, 
		\]
		because $W-W=\{0, 1, 2, 3\}$. 
	\end{exa}
	
	The following two examples are considered in \cite{Converge-of-dual} as case studies for Question 1: 

	\begin{exa}
		When
		\[
			\mathcal{X}=(\mathbb{N}_0)^2, \qquad W=\{(0, 0), (1, 1), (1, 2)\},
		\] 
		$\mathscr{S}(W)$ is empty. 
		Indeed, we have 
		\begin{align*}
			W-W&=\{(0, 0), (0, 1), (1, 1), (1, 2)\}, \\
			\mathcal{P}(M)&=\mathcal{P}((W-W)^c)=\{(0, 0), (0, 1), (1, 2)\}\neq W. 
		\end{align*}
	\end{exa}
	
	\begin{exa}
		When 
		\[
			\mathcal{X}=(\mathbb{N}_0)^2, \qquad W=\{(0, 0), (0, 1), (1, 0), (1, 1), (3, 3)\}, 
		\]
		$\mathscr{S}(W)$ is non-empty. 
		Indeed, we have 
		\begin{align*}
			W-W&=\{(0, 0), (0, 1), (1, 0), (1, 1), (2, 2), (2, 3), (3, 2), (3, 3)\}, \\
			\mathcal{P}(M)&=\mathcal{P}((W-W)^c)=\{(0, 0), (0, 1), (1, 0), (1, 1), (3, 3)\}=W. 
		\end{align*}
	\end{exa}
	
	These results are consistent with the report by Larsson~\cite{Converge-of-dual}.


\section{A sufficient condition for $S$ to be the minimum element of $\mathscr{S}(\mathcal{P}(S))$}
	Next, we consider a sufficient condition for $S$ to be the minimum element of $\mathscr{S}(\mathcal{P}(S))$. 
	The minimum element of $\mathscr{S}(W)$ does not always exist even if $\mathscr{S}(W)$ is non-empty. 
	We can see this point by the following example: 
	
	\begin{exa}
		When  
		\[
			\mathcal{X}=\mathbb{N}_0,\qquad W=11\mathbb{N}_0+\{0, 3, 6\}=\{0, 3, 6, 11, 14, 17, 22, \ldots\}, 
		\]
		the minimum element does not exist in $\mathscr{S}(W)$. 
		Indeed, $\mathscr{S}(W)$ contains 
		\[
			\{1, 2, 4, 9\}, \qquad
			\{1, 2, 7, 9\}, \qquad
			\{1, 2, 9, 10\}
		\]
		and each of these is minimal. 
	\end{exa}
	
		We give a sufficient condition for $S$ to be the minimum element of $\mathscr{S}(\mathcal{P}(S))$. 
		This condition is written as follows: 

	\begin{thm}[Restatement of Theorem \ref{thm: sufficient-of-minimum-ab}]\label{thm: sufficient-of-minimum-element}
		\thmminimum
	\end{thm}

	We conjecture that the converse also holds. 
	See Section 4. 
	
	\begin{proof}
		Suppose that $(S-M)\cap W=\{\vec{0}\}$. 
		We show that for any element $S_1\in\mathscr{S}(W)$, we have $S\subset S_1$. 
		Take any $s\in S$. 
		Then, we have 
		\[
			s\in S\subset\mathcal{N}(S)=\mathcal{N}(S_1)=W+S_1. 
		\]
		Namely, we have $\{s\} \cap (W+S_1)\neq\emptyset$. 
		Applying Lemma~\ref{lem: rewrite-sum-of-set} to this, we have $(s- S_1)\cap W\neq\emptyset$. 
		On the other hand, since $s\in S$ and $S_1\subset M$, we have
		\[
			(s-S_1)\cap W\subset (S-M)\cap W=\{\vec{0}\}. 
		\]
	Since $(s-S_1)\cap W$ is non-empty, we have $(s-S_1)\cap W=\{\vec{0}\}$. 
	Thus, we have $\vec{0}\in s-S_1$. 
	Namely, we have $s\in S_1$. 
	\end{proof}
	
	We examine some examples. 

	\begin{exa}
		Standard Nim is a game defined by 
		\[
			\mathcal{X}=(\mathbb{N}_0)^n, \qquad S=\{(s_1, \ldots, s_n)\mid \exists!i, s_i> 0\}. 
		\]
		This subtraction set is minimum in $\mathscr{S}(\mathcal{P}(S))$. 
		Let us check this by using Theorem~\ref{thm: sufficient-of-minimum-element}. 
		It is well known that
		\[
			\mathcal{P}(S)=\{(p_1,\ldots, p_n)\mid p_1\oplus\cdots\oplus p_n=0\}, 
		\]
		where the operation $\oplus$ is the bitwise XOR operation. 
		While $M=(\mathcal{P}(S)-\mathcal{P}(S))^c$ cannot be expressed in a simple formula, we see that $S-M=S\cup\{\vec{0}\}$ without considering the structure of  M.  
		This is because any element outside of $S \cup \{\vec{0}\}$ cannot be subtracted from any element of $S$. 
		Namely, we have $S-x = \emptyset$ for all $x \in (S \cup \{\vec{0}\})^c$. 
		In addition, since $M$ is maximum in $\mathscr{S}(W)$, we have $S \subset M$ and $\vec{0}\notin M$.
		Therefore, $S-M$ is calculated as follows: 
		\begin{align*}
			S-M&=S-(S\cup(M\smallsetminus S))\\
			&=(S-S)\cup(S-(M\smallsetminus S))\\
			&=S-S\\
			&=S\cup\{\vec{0}\}. 
		\end{align*}
		In addition, since $S$ and $\mathcal{P}(S)$ are always disjoint, it follows that $(S-M)\cap\mathcal{P}(S)=\{\vec{0}\}$. 
		Therefore, $S$ is minimum in $\mathscr{S}(\mathcal{P}(S))$. 
	\end{exa}

	\begin{exa}
		As seen at the outset of this section, when
		\[
			\mathcal{X}=\mathbb{N}_0, \qquad S=\{1, 2, 9, 10\}, 
		\]
		we have
		\[
			\mathcal{P}(S)=11\mathbb{N}_0+\{0, 3, 6\}, 
		\]
		and $S$ is not minimum in $\mathscr{S}(\mathcal{P}(S))$. 
		Therefore, the following relation does not hold: 
		\[
			(S-M)\cap\mathcal{P}(S)=\{\vec{0}\}. 
		\]
		Here, $M=(\mathcal{P}(S)-\mathcal{P}(S))^c$. 
		We can verify this fact directly as follows. 
		First, we have
		\[
			M=11\mathbb{N}_0+\{1, 2, 4, 7, 9, 10\}. 
		\]
		Secondly, $S-M$ is calculated as follows: 
		\begin{align*}
			S-M
			&=\{1, 2, 9, 10\}-(11\mathbb{N}_0+\{1, 2, 4, 7, 9, 10\})\\
			&=\{0, 1, 2, 3, 5, 6, 7, 8, 9\}. 
		\end{align*}		
		Finally, we have
		\[
			(S-M)\cap\mathcal{P}(S)=\{0, 1, 2, 9\}\neq\{\vec{0}\}. 
		\]
	\end{exa}

	Next, we prove that the family $\mathscr{S}(W)$ is convex. 
	\begin{thm}[Restatement of Theorem \ref{thm: convexity-of-S(W)-ab}]
		\thmconvexity
	\end{thm}
	\begin{proof}
		By Theorem~\ref{thm: criterion-for-P-position}, it suffices to show that $\mathcal{X}=W\sqcup(W+S)$. 
		Since $S_1, S_2\in\mathscr{S}(W)$, we have 
		\[
			\mathcal{X}=W\sqcup(W+S_1), \qquad\mathcal{X}=W\sqcup(W+S_2). 
		\]
		Therefore, we have $W+S_1=W+S_2$. 
		By the condition $S_1 \subset S \subset S_2$, we have 
		\[
			W+S_1 \subset W+S \subset W+S_2. 
		\]
		Combining these, we see that these three sets are all equal. 
		Therefore, we have $\mathcal{X}=W\sqcup(W+S)$. 
	\end{proof}
	
	By this convexity and Theorem \ref{thm: maximum-element}, 
	we can enumerate every element of $\mathscr{S}(W)$ provided that the minimum element exists. 

	\begin{cor}[Restatement of Corollary \ref{cor: describe-S(W)-ab}]\label{cor: describe-S(W)}
		\cordescribe
	\end{cor}

	By applying this corollary, we can exhaustively list 
	$\mathscr{S}(W)$ for P-position sets that possess a minimum 
	element, such as those in Elementary School Nim and Classical Nim.
	This further demonstrates the utility of Theorem~\ref{thm: sufficient-of-minimum-element}. 


\section{Open problem of minimum element of $\mathscr{S}(W)$ and reflexivity}	

	In the previous section, we discussed a sufficient condition for an element to be the minimum of $\mathscr{S}(W)$. 
	In this section, we discuss how to find the minimum element by using the concept of reflexivity. 
	Here, for $S\subset\mathcal{X}\smallsetminus\{\vec{0}\}$, we define the dual of $S$ by $S^*=\mathcal{P}(S)\smallsetminus\{\vec{0}\}$ and $S$ is reflexive when $(S^*)^*=S$. 
	Regarding reflexivity, the following result is known: 
	
	\begin{thm}[Maki \cite{Reflexive-and-minimal}]\label{thm: reflexive-and-minimal}
		When $W\smallsetminus\{\vec{0}\}$ is reflexive, $(W\smallsetminus\{\vec{0}\})^*$ is minimal in $\mathscr{S}(W)$. 
	\end{thm}
	
	Thus, we can regard $(W\smallsetminus\{\vec{0}\})^*$ as a candidate for the minimum element of $\mathscr{S}(W)$, because the minimum element is the unique minimal element. 
	Namely, the following remark holds: 

	\begin{rem}
		When $\mathscr{S}(W)$ has the minimum element and $W\smallsetminus\{\vec{0}\}$ is reflexive, $(W\smallsetminus\{\vec{0}\})^*$ is the minimum element. 
	\end{rem}
	
	Using these facts, we can identify the minimum element of $\mathscr{S}(7\mathbb{N}_0 + \{0, 3\})$ as follows: 
	\begin{exa}
		Let us consider the case 
		\[
			\mathcal{X}=\mathbb{N}_0, \qquad W=7\mathbb{N}_0 + \{0, 3\}
			=\{0, 3, 7, 10, 14, 17, \ldots\}. 
		\]
		Then, 
		\[
			W\smallsetminus \{0\}=\{3, 7, 10, 14, 17, 21, \ldots\}
		\]
		is reflexive. 
		Indeed, by a direct calculation, we have
		\begin{align*}
			\{3, 7, 10, 14, 17, 21, \ldots\}^*&=\{1, 2, 6\}, \\
			\{1, 2, 6\}^*&=\{3, 7, 10, 14, 17, 21, \ldots\}. 
		\end{align*}
		Let us focus on $S=(W \smallsetminus \{0\})^*=\{1, 2, 6\}$. 
		Then, $S$ is actually the minimum element of $\mathscr{S}(W)$. 
		We verify this using Theorem~\ref{thm: sufficient-of-minimum-element}. 
		The set $M=(W-W)^c$ is as follows: 
		\begin{align*}
			M=7\mathbb{N}_0+\{1, 2, 5, 6\}. 
		\end{align*}
		Thus, we have $S-M=\{0, 1, 4, 5\}$. 
		Hence $(S-M)\cap W=\{0\}$. 
		By Theorem~\ref{thm: sufficient-of-minimum-element}, $S$ is minimum. 
	\end{exa}
	
	Next, we conjecture that the converse of Theorem~\ref{thm: sufficient-of-minimum-element} holds. 
	Namely, we make the following conjecture: 
	
	\begin{conj}\label{conj: necessary-of-minimum-element}
		If $S$ is minimum in $\mathscr{S}(W)$, the following holds: 
		\[
			(S - M)\cap W=\{\vec{0}\}. 
		\]
		Here, $M=(W-W)^c$. 
	\end{conj}

	If this conjecture holds, we obtain the following relationship between the existence of a smallest element in $\mathscr{S}(W)$ and reflexivity. 

	\begin{thm}[Conditional on Conjecture~\ref{conj: necessary-of-minimum-element}]\label{thm: no-reflexive-no-minimum}
		When $\mathscr{S}(W)$ has the minimum element, $W\smallsetminus\{\vec{0}\}$ is reflexive. 
		Namely, $\mathscr{S}(W)$ has no minimum element, when $W\smallsetminus\{\vec{0}\}$ is not reflexive. 
	\end{thm}
	
	\begin{exa}
		Let us consider the case 
		\[
			\mathcal{X}=\mathbb{N}_0, \qquad W=5\mathbb{N}_0+\{0, 1\}. 
		\]
		Then, $W\smallsetminus\{0\}$ is not reflexive. 
		Indeed, we have
		\[
			(W\smallsetminus\{0\})^*=\{2, 4\},  \qquad
			((W\smallsetminus\{0\})^*)^*=(6\mathbb{N}_0+\{0, 1\})\smallsetminus\{0\}\neq W\smallsetminus\{0\}. 
		\]
		Thus, under the assumption of Conjecture~\ref{conj: necessary-of-minimum-element}, we see that $\mathscr{S}(W)$ has no minimum element. 
	\end{exa}

		To prove Theorem~\ref{thm: no-reflexive-no-minimum}, we recall the following theorem on reflexivity: 

	\begin{thm}[Larsson \cite{Converge-of-dual}]\label{thm: Larsson's-criterion}
		$S\subset\mathcal{X}\smallsetminus\{\vec{0}\}$ is reflexive, if and only if $(S-S)\smallsetminus\{\vec{0}\}\subset\mathcal{N}(S)$. 
	\end{thm}
	
	\begin{proof}[Proof of Theorem~\ref{thm: no-reflexive-no-minimum}]
	Assume Conjecture~\ref{conj: necessary-of-minimum-element}. 
	We also assume that $\mathscr{S}(W)$ has the minimum element $S$ 
	and we put $M=(W-W)^c$, which is maximum in $\mathscr{S}(W)$. 
	By the Conjecture~\ref{conj: necessary-of-minimum-element}, we have $(S-M)\cap W=\{\vec{0}\}$. 
	Since $S\subset M$, we have
	\[
		(S-S)\cap W\subset (S-M)\cap W. 
	\]
	Combing $\vec{0}\in S-S$ and $\vec{0} \in W$ with this, 
	we have  $(S-S)\cap W=\{\vec{0}\}$. 
	Thus we have
	\[
		(S-S)\smallsetminus\{\vec{0}\}\subset W^c=(\mathcal{P}(S))^c=\mathcal{N}(S). 
	\]
	By Theorem~\ref{thm: Larsson's-criterion}, we see that $S$ is reflexive. 
	\end{proof}

	By Theorem~\ref{thm: no-reflexive-no-minimum}, 
	we can see the non-existence of the minimum element when $W\smallsetminus\{\vec{0}\}$ is not reflexive. 
	
	The following corollary of Theorems~\ref{thm: reflexive-and-minimal} and \ref{thm: no-reflexive-no-minimum} is also powerful: 
	
	\begin{cor}[Conditional on Conjecture~\ref{conj: necessary-of-minimum-element}]\label{cor: which-is-minimum}
		When $\mathscr{S}(W)$ has the minimum element, $(W\smallsetminus\{\vec{0}\})^*$ is minimum in $\mathscr{S}(W)$. 
	\end{cor}
	
	Combining Conjecture~\ref{conj: necessary-of-minimum-element}, and Corollary~\ref{cor: which-is-minimum}, 
		we obtain the following criterion for the existence of the minimum element: 

	\begin{cor}[Conditional on Conjecture~\ref{conj: necessary-of-minimum-element}]\label{thm: criterion-existence-minimum}
		The following two conditions are equivalent:
		\begin{enumerate}
			\item[\textup{(I)}] $\mathscr{S}(W)$ has the minimum element. 
			\item[\textup{(II)}] $((W\smallsetminus\{\vec{0}\})^*-(W-W)^c)\cap W=\{\vec{0}\}$. 
		\end{enumerate} 
	\end{cor}
	
	\begin{proof}
		The implication $\mathrm{(I)}\Leftarrow\mathrm{(II)}$ is trivial from Theorem~\ref{thm: sufficient-of-minimum-element}. 
		Let us prove $\mathrm{(I)}\Rightarrow\mathrm{(II)}$ under the assumption of Conjecture~\ref{conj: necessary-of-minimum-element}. 
		We assume the condition (I). 
		Then, by Corollary~\ref{cor: which-is-minimum}, $(W\smallsetminus\{\vec{0}\})^*$ is minimum in $\mathscr{S}(W)$. 
		Applying Conjecture~\ref{conj: necessary-of-minimum-element} to this, we have (II). 
	\end{proof}
	
\section{Acknowledgments}

	The author is grateful to Minoru Itoh, Masato Shinoda for reading my draft and giving helpful feedback.

\end{document}